\documentclass[11pt,a4paper]{amsart}
\usepackage{amssymb}
\usepackage{lmodern}
\usepackage{microtype}
\usepackage[a4paper,margin=27mm]{geometry}
\usepackage[backend=biber,style=numeric,sorting=nyt,maxbibnames=99,
  doi=false,isbn=false,url=false,eprint=true]{biblatex}
\DeclareFieldFormat{labelnumberwidth}{#1\addperiod}
\AtEveryBibitem{\clearfield{eprintclass}}
\usepackage[colorlinks=true,linkcolor=black,citecolor=black,urlcolor=black,
  pdftitle={Polynomial vertex growth under nonnegative Ollivier--Ricci curvature},
  pdfauthor={Yanlong Ding, Shiping Liu, and Chiyu Zhou}]{hyperref}
\newtheorem{theorem}{Theorem}[section]
\newtheorem{proposition}[theorem]{Proposition}
\newcommand{\pmin}{P_{\min}}
\newcommand{\Phat}{\widehat P}
\newcommand{\abs}[1]{\lvert#1\rvert}
\title[Polynomial growth under nonnegative Ricci curvature]{A short proof of polynomial growth under
nonnegative Ollivier--Ricci curvature}

\author{Yanlong Ding}
\address{\textnormal{Yanlong Ding:}\endgraf\nobreak\indent School of Mathematical Sciences, University of Science and Technology of China, Hefei 230026, China.}
\email{dylustc@mail.ustc.edu.cn}

\author{Shiping Liu}
\address{\textnormal{Shiping Liu:}\endgraf\nobreak\indent School of Mathematical Sciences, University of Science and Technology of China, Hefei 230026, China.}
\email{spliu@ustc.edu.cn}

\author{Chiyu Zhou}
\address{\textnormal{Chiyu Zhou:}\endgraf\nobreak\indent School of Mathematical Sciences, University of Science and Technology of China, Hefei 230026, China.}
\email{dovong@mail.ustc.edu.cn}

\date{December 3, 2026}

\begin{document}
\begin{abstract}
We consider a weakly reversible Markov chain whose positive off-diagonal transition probabilities are bounded away from zero. We prove that such a chain has polynomial growth with respect to counting measure whenever it has nonnegative Ollivier-Ricci curvature. Our short proof relies on estimates for the Laplacian of the distance function to a sphere.

%In this paper, we prove that every connected simple graph with nonnegative Ollivier--Ricci curvature and maximum degree $\Delta\ge2$ satisfies \[    \abs{B(o,R)}\le(1+R)^{2\Delta-2}     \qquad(o\in V,\ R\ge0).\]The result extends to weakly reversible Markov chains whose positive off-diagonal transition probabilities are bounded away from zero.
\end{abstract}
\maketitle

\section{Introduction}
Ollivier defined the Ricci curvature of a Markov chain by comparing the
transport distance between two one-step laws with the distance between their starting points \cite{Ollivier}. %An infinitesimal version of this curvature for graphs was introduced by Lin, Lu and Yau \cite{LLY}.
He asked for an analogue of Bishop--Gromov comparison with respect to his curvature notion \cite[Problem~L]{Survey}. Particularly, one ask whether a bounded-degree graph with nonnegative Ollivier--Ricci curvature has polynomial volume growth. 

Salez proved that bounded-degree graphs of nonnegative Ollivier--Ricci curvature cannot form an expander family \cite{SalezGAFA}, answering the \cite[Problem~T]{Survey}. This no expander property is weaker than polynomial volume growth. 
Later, subexponential volume growth results have been established by Hutchcroft and M\"unch in an earlier arXiv version of \cite{BHM} and by Zhou \cite{Zhou}.
Subsequently, Brena, Hutchcroft and M\"unch \cite{BHM}
proved polynomial growth for transitive graphs with nonnegative Ollivier--Ricci curvature. We learned about Brena, Hutchcroft, and M\"unch's proof of polynomial volume growth for reversible Markov chains with nonnegative Ollivier--Ricci curvature through M\"unch's talk~\cite{MunchSanya}.  

In this paper, we give a short direct proof of polynomial growth under nonnegative Ollivier--Ricci curvature. We only require the Markov chain to be weakly reversible. And our polynomial growth result is with respect to the counting measure.

As we were preparing to post this paper, we became aware of the beautiful work
of Bai, Cheng, and Hua~\cite{baichenghua}, who proved polynomial volume
growth for bounded-degree graphs with nonnegative Lin--Lu--Yau
curvature.
Our proof uses a different approach.

%with the explicit exponent $2\Delta-2$ for simple random walk on graphs of maximum degree $\Delta>1$. The argument also applies to weakly reversible Markov kernels whose positive off-diagonal transition probabilities are bounded away from zero.

\section{Main Result}

Throughout the paper, we assume that $P$ is an irreducible Markov kernel
on a finite or countably infinite set $V$ with $\abs{V}>2$.
Following \cite[Definition~2.2]{Salez},
we call $P$ \emph{weakly reversible} if, for distinct $x,y\in V$,
\[
        P(x,y)>0 \,\,\text{if and only if}\,\, P(y,x)>0.
\]
The support of $P$ therefore determines a connected undirected graph on
$V$: we write $x\sim y$ whenever $x\ne y$ and $P(x,y)>0$.
Let $d: V\times V\to \mathrm{R}$ be the graph distance. 
For any $o\in V$, we denote the ball and sphere with radius $R$ by
\[
       B(o,R):=\{y\in V:d(o,y)\le R\},\quad
       S(o,R):=\{y\in V:d(o,y)=R\}.
\]

For probability measures $\mu,\nu$ on $V$, their
\emph{$1$-Wasserstein distance} is defined as
\[
       W_1(\mu,\nu):=\inf_{\pi}\sum_{u,v\in V}d(u,v)\pi(u,v),
\]
where the infimum is taken over all couplings $\pi$ of $\mu$ and $\nu$.

Let
\(\Phat:=\frac12(I+P)
\)
be the $1/2$-lazy version of $P$, and write $\Phat_x=\Phat(x,\cdot)$.
We say that $P$ has
\emph{nonnegative Ollivier--Ricci curvature} if
\begin{equation}\label{eq:curvature}
       W_1(\Phat_x,\Phat_y)\le 1, \quad\text{whenever }x\sim y.
\end{equation}

For the Markov chain $P$, the corresponding Laplacian is defined as $L:=P-I$. Thus, $Lf(x)=\sum_yP(x,y)(f(y)-f(x))$. Let us denote by
\begin{equation}\label{eq:parameters}
       \pmin=\inf\{P(x,y):x\ne y,\ P(x,y)>0\}.
\end{equation}

If $\pmin>0$, each vertex has at most $\lfloor1/\pmin\rfloor$ neighbors.
In particular, balls of finite radius are finite.
Since the support graph is connected and $\abs{V}>2$, some vertex has
at least two neighbors, so $\pmin\le1/2$.

\begin{theorem}\label{thm:main}
Let $P$ be a weakly reversible Markov kernel with nonnegative
Ollivier--Ricci curvature and $\pmin>0$.
For every $o\in V$ and every real $R\ge0$, we have
\begin{equation}\label{eq:ball}
       \abs{B(o,R)}
       \le \binom{\lfloor R\rfloor+\lfloor 2/\pmin\rfloor-2}
                 {\lfloor 2/\pmin\rfloor-2}
       \le (1+R)^{\lfloor 2/\pmin\rfloor-2}.
\end{equation}
\end{theorem}
 Our result tells that, for a locally finite connected graph with volume growth faster than polynomial, there exists no weights with $P_{\min}>0$ of nonnegative Ollivier-Ricci curvature.

For simple random walk on
a connected simple graph of maximum degree $\Delta\ge2$, one has $\pmin=1/\Delta$. Hence
\[
       \abs{B(o,R)}\le\binom{\lfloor R\rfloor+2\Delta-2}{2\Delta-2}
       \le(1+R)^{2\Delta-2}.
\]

\section{Proof}

For a nonempty finite set $A\subset V$, we write
$d_A(v):=\min_{a\in A}d(v,a)$. Note that the function $d_A$ is $1$-Lipschitz by the triangle inequality.

\begin{proposition}\label{prop:cardinality}
Under the assumptions of Theorem~\ref{thm:main}, let $\ell\ge0$ and $k\ge1$
be integers, and let $\varnothing\ne A\subseteq S(x,\ell)$. If
$Ld_A(x)>1-k\pmin$, then
\begin{equation}\label{eq:sphere}
       \abs{A}\le\binom{\ell+j}{j},\quad\text{with}\,\, j:=\max\{0,k-4\}.
\end{equation}
\end{proposition}

\begin{proof}
We first establish a comparison along shortest paths. For any neighboring vertices $u\sim v$ satisfying
$d_A(u)-d_A(v)=1$, we have 
\begin{equation}\label{eq:distance-monotonicity}
       Ld_A(v)\ge Ld_A(u).
\end{equation}
Indeed, we have for any coupling $\pi$ of $\Phat_u$ and $\Phat_v$,
\[
 \Phat d_A(u)-\Phat d_A(v)
 =\sum_{a,b}\bigl(d_A(a)-d_A(b)\bigr)\pi(a,b)
 \le\sum_{a,b}d(a,b)\pi(a,b).
\]
The infimum of the right-hand side over $\pi$ equals
$W_1(\Phat_u,\Phat_v)$, which is at most one by \eqref{eq:curvature}. Then \eqref{eq:distance-monotonicity} follows from inserting $\Phat=I+\tfrac12L$ into the above estimate.

We claim that $|A|=1$ if 
\begin{equation}\label{eq:singleton-threshold}
       Ld_A(x)>1-4\pmin.
\end{equation}
Indeed, suppose that $A$ contains two distinct vertices $v_1,v_2$, and choose
two shortest paths from $x$ to them. For any vertex $w$ in either path, we have $d_A(w)=\ell-d(x,w)$. Hence, by applying \eqref{eq:distance-monotonicity}, we have $Ld_A(x)\leq Ld_A(w)$.
Let $v$ be a common vertex of the two paths with distinct next vertices along the two paths $y_1$ and $y_2$. Notice that such a vertex $v$ always exists since $v_1\neq v_2$. Therefore, we derive from the $1$-Lipschitz property of $d_A$ that
\[
       Ld_A(x)\le Ld_A(v)
       \le1-2\bigl(P(v,y_1)+P(v,y_2)\bigr)
       \le1-4\pmin,
\]
which contradicts to \eqref{eq:singleton-threshold}. This proves the claim.

We prove the assertion \eqref{eq:sphere} for all centers $x$ and all nonempty
$A\subseteq S(x,\ell)$ by induction on $\ell+k$. If $\ell=0$, then
$A=\{x\}$. If $k\le4$, the hypothesis implies $Ld_A(x)>1-4\pmin$,
so $\abs{A}=1$ by the above claim.
In either case \eqref{eq:sphere} holds.

Next, we suppose $\ell\ge 1$ and $k\ge5$, so $j=k-4\ge1$.
Choose the vertex $z\sim x$ on a shortest path from $x$ to a vertex of $A$, and partition $A$ into 
\[
       A_+=\{a\in A:d(z,a)=\ell-1\},\,\,\text{and}\,\,
       A_-=A\setminus A_+.
\]
Then $A_+\ne\varnothing$, $d_A(z)=\ell-1$, and
\eqref{eq:distance-monotonicity} gives $Ld_A(z)\ge Ld_A(x)$.
Moreover, $d_{A_+}\ge d_A$ with equality at $z$. Positivity of the
transition probabilities gives
\[
       Ld_{A_+}(z)\ge Ld_A(z)\ge Ld_A(x)>1-k\pmin.
\]
Since $A_+\subseteq S(z,\ell-1)$, induction at $(\ell-1,k)$ yields
\begin{equation}\label{eq:plus}
       \abs{A_+}\le\binom{\ell+j-1}{j}.
\end{equation}
If $A_-=\varnothing$, this already implies \eqref{eq:sphere}.
Otherwise, $d_{A_-}(z)\ge\ell=d_A(z)+1$.
Since $d_{A_-}\ge d_A$ everywhere and both functions equal $\ell$ at $x$, we obtain
\[
\begin{aligned}
       Ld_{A_-}(x)-Ld_A(x)
       &=\sum_yP(x,y)\bigl(d_{A_-}(y)-d_A(y)\bigr)\\
       &\ge P(x,z)\bigl(d_{A_-}(z)-d_A(z)\bigr)\ge\pmin.
\end{aligned}
\]
Thus $Ld_{A_-}(x)>1-(k-1)\pmin$. Applying induction at $(\ell,k-1)$ gives
\[
       \abs{A_-}\le\binom{\ell+j-1}{j-1}.
\]
In each application of induction,  the sum of the parameters decreases by one. Adding the two bounds and using Pascal's identity proves
\[
       \abs{A}\le\binom{\ell+j-1}{j}
                 +\binom{\ell+j-1}{j-1}
                 =\binom{\ell+j}{j}.\qedhere
\]
\end{proof}

\begin{proof}[Proof of Theorem~\ref{thm:main}]
Since $d_A$ is $1$-Lipschitz, we have
\[
       Ld_A(x)\ge-1>1-k\pmin,
\]
where
\(k=\left\lfloor\frac2{\pmin}\right\rfloor+1.\)

Applying Proposition~\ref{prop:cardinality} to each nonempty sphere
$S(o,\ell)$ gives
\[
       \abs{S(o,\ell)}\le\binom{\ell+j}{j}.
\]
Summing over
$0\le\ell\le\lfloor R\rfloor$ yields
\[
\begin{aligned}
       \abs{B(o,R)}
       &\le\sum_{\ell=0}^{\lfloor R\rfloor}\binom{\ell+j}{j}
        =\binom{\lfloor R\rfloor+j+1}{j+1}\\
       &=\prod_{i=1}^{j+1}\left(1+\frac{\lfloor R\rfloor}{i}\right)
        \le(1+R)^{j+1}.
\end{aligned}
\]
Since $\pmin\le1/2$, we have $k\geq 5$ and hence
\[
       j:=\max\{0,k-4\}=\left\lfloor\frac2{\pmin}\right\rfloor-3.
\]
Therefore, we prove \eqref{eq:ball}.
\end{proof}
\appendix
\section{An improved growth bound}\label{app:improved-growth}

The growth exponent can be improved by choosing a vertex that minimizes the sum
of distances to the vertices of a ball and applying
Proposition~\ref{prop:cardinality} to suitable subsets of spheres about
this vertex.

\begin{theorem}\label{thm:improved-growth}
Under the assumptions of Theorem~\ref{thm:main}, if $\pmin\le1/3$, then
there is a constant $C=C(\pmin)<\infty$ such that for any $o\in V$ and $R\geq 0$ that
\begin{equation}\label{eq:improved-growth}
       \abs{B(o,R)}\le C(1+R)^{\lfloor1/\pmin\rfloor-2}.
\end{equation}
If otherewise $\pmin>1/3$, then
\[
       \abs{B(o,R)}\le2\lfloor R\rfloor+1.
\]
\end{theorem}

\begin{proof}
If $\pmin>1/3$, every vertex has at most two neighbors, so every sphere
of positive radius has at most two vertices. This proves the stated
linear bound. We henceforth assume $\pmin\le1/3$ and set
\[
       k=\lfloor1/\pmin\rfloor+1,\qquad
       \delta=k\pmin-1>0,\qquad j=k-4\ge0.
\]
Fix $o\in V$ and $R\ge0$, and put $r=\lfloor R\rfloor$. Write $d_a(v):=d(v,a)$ and consider
\[
       F(v):=\sum_{a\in B(o,r)}d_a(v).
\]
The function $F$ attains its minimum at some $x\in B(o,2r)$.
Indeed, if $v\notin B(o,2r)$, then for every $a\in B(o,r)$,
\[
       d(v,a)\ge d(v,o)-d(o,a)>r\ge d(o,a),
\]
so $F(v)>F(o)$. In particular, $B(o,r)\subseteq B(x,3r)$.

At the minimum, we have $LF(x)\ge0$. Since each $d_a$ is $1$-Lipschitz,
$Ld_a(x)\le1$. Define
\[
       B(o,r;\delta):=\{a\in B(o,r):Ld_a(x)>-\delta\}.
\]
It follows that
\[
       0\le LF(x)=\sum_{a\in B(o,r)}Ld_a(x)
       \le\abs{B(o,r;\delta)}-\delta\bigl(\abs{B(o,r)}-\abs{B(o,r;\delta)}\bigr),
\]
and hence
\begin{equation}\label{eq:good-fraction}
       \abs{B(o,r)}\le\frac{1+\delta}{\delta}\abs{B(o,r;\delta)}.
\end{equation}

For each integer $0\le\ell\le3r$, partition $B(o,r;\delta)\cap S(x,\ell)$
by placing two vertices $a,b$ in the same class exactly when
\[
       d(y,a)=d(y,b),\,\,\text{for every }y\sim x.
\]
For each neighbor $y$ of $x$, the distance $d(y,a)$ belongs to
$\{\ell-1,\ell,\ell+1\}$. Since $x$ has at most
$\lfloor1/\pmin\rfloor=k-1$ neighbors, there are at most $3^{k-1}$
classes.

Let $A$ be a nonempty class. All its vertices are at distance $\ell$
from $x$, and, for each fixed neighbor $y$ of $x$, the distance $d(y,a)$
is independent of $a\in A$. Taking the minimum over $A$ therefore gives,
for any $a\in A$, and $v=x$ or $v\sim x$,
\[
       d_A(v)=d_a(v).
\]
The Laplacian at $x$ depends only on these values, so
\[
       Ld_A(x)=Ld_a(x)>-\delta=1-k\pmin.
\]
Proposition~\ref{prop:cardinality} therefore gives
\[
       \abs{A}\le\binom{\ell+j}{j}.
\]
Summing over all classes and radii, and using \eqref{eq:good-fraction},
we obtain
\[
\begin{aligned}
       \abs{B(o,R)}
       &\le\frac{1+\delta}{\delta}\,3^{k-1}
            \sum_{\ell=0}^{3r}\binom{\ell+j}{j}\\
       &=\frac{k\pmin}{k\pmin-1}\,3^{k-1}
            \binom{3r+k-3}{k-3}\\
       &\le\frac{k\pmin}{k\pmin-1}\,3^{2k-4}
            (1+R)^{k-3}.
\end{aligned}
\]
Here we used $1+3r\le3(1+R)$. Since
$k-3=\lfloor1/\pmin\rfloor-2$, this proves
\eqref{eq:improved-growth}.
\end{proof}

\section*{Acknowledgments}
This work was supported by the Scientific Research Innovation Capability
Support Project for Young Faculty (Grant No.\ SRICSPYF-ZY2025160) and the
National Natural Science Foundation of China (Grant No.\ 12431004).

\section*{Disclosure of AI assistance}
Generative artificial-intelligence tools were used to develop the proofs
and assist with exposition. The authors take responsibility for the
mathematical content and its verification.

\printbibliography

\end{document}